\documentclass[11pt]{amsart}
\usepackage[T1]{fontenc}
\usepackage{lmodern}
\usepackage{amsmath,amssymb,amsthm}
\usepackage[margin=26mm]{geometry}
\usepackage{microtype}
\usepackage[hidelinks]{hyperref}

\newtheorem{thm}{Theorem}
\newtheorem{lem}[thm]{Lemma}
\newtheorem{prop}[thm]{Proposition}
\newtheorem{cor}[thm]{Corollary}
\newtheorem{rem}[thm]{Remark}

\newcommand{\R}{\mathbb R}
\newcommand{\T}{\mathbb T}
\newcommand{\Z}{\mathbb Z}
\newcommand{\cI}{\mathcal I}
\newcommand{\e}{\mathrm e}
\newcommand{\supp}{\operatorname{supp}}
\newcommand{\avg}[2]{\langle #1\rangle_{#2}}
\newcommand{\essinf}{\operatorname*{ess\,inf}}

\title[Weighted endpoint estimates for the Rubio de Francia square function]{A counterexample to the weighted endpoint estimate\\
for the Rubio de Francia square function}

\author{Sebastian Kr\'ol}
\address{S. Kr\'ol, Faculty of Mathematics and Computer Science, Adam Mickiewicz University Pozna{\'n}, Uniwersytetu Pozna{\'n}skiego 4, 61-614 Pozna{\'n}, Poland}
\email{sebastian.krol@amu.edu.pl}

\begin{document}

\thanks{}
%\keywords{}



\date{\today}

\begin{abstract}
We construct an even, continuous Muckenhoupt $A_1$ weight
$w\geq1$ on $\R$ and a countable family $\cI$ of pairwise
disjoint bounded intervals for which the Rubio de Francia
square function $S^{\cI}$ is unbounded on $L^2(w)$.
This provides a negative answer to a question posed by
Rubio de Francia in 1985.

On the circle $\T=\R/\Z$, we construct an even $A_1$ weight
$v\geq1$ and a countable family of pairwise disjoint blocks
in $\Z$ for which the associated square function is unbounded
on $L^2(\T,v\,dx)$. We also show that, in the class of even,
continuous periodic $A_1$ weights, no uniform weighted $L^2$
estimate for the square function holds with a constant depending
only on an upper bound for the $A_1$ characteristic.
\end{abstract}

\renewcommand{\subjclassname}{\textup{2010} Mathematics Subject Classification}

\maketitle

\section{Introduction}
We denote by $\widehat f$ the Fourier transform of
$f\in L^2(\R)$, with the convention that
$$
\widehat f(\xi)=\int_\R f(x)\e^{-2\pi i x\xi}\,dx
\qquad\bigl(f\in L^1(\R)\cap L^2(\R)\bigr).
$$
Throughout the paper, by an interval in $\R$ we mean
an interval with nonempty interior. For an interval $I\subset\R$, we denote by $S_I$ the Fourier
projection on $L^2(\R)$ determined by
$\widehat{S_I f}=\mathbf{1}_I\widehat f$ for all $f\in L^2(\R)$.
For a family $\cI$ of intervals in $\R$ with
pairwise disjoint interiors, we define the associated square
function by
$$
S^{\cI}f(x)=\left(\sum_{I\in\cI}|S_I f(x)|^2\right)^{1/2}.
$$
We note that any such family is at most countable and that
the definition of $S_I$ is independent of whether the endpoints
of $I$ are included. By Plancherel's theorem, we have
$$
\|S^{\cI}f\|_{L^2(\R)}^2
=\sum_{I\in\cI}\int_I|\widehat f(\xi)|^2\,d\xi
\leq\|f\|_{L^2(\R)}^2,
\qquad f\in L^2(\R).
$$
Thus, for every such family $\cI$, the square function
$S^{\cI}$ defines a sublinear contraction on $L^2(\R)$.

We recall that a weight on $\R$ is a locally integrable function
which is positive almost everywhere. For a weight $w$, we write
$L^p(w):=L^p(\R,w\,dx)$. The Muckenhoupt class $A_1(\R)$
consists of all weights $w$ for which
$$
[w]_{A_1(\R)}
:=\sup_J\frac{\avg{w}{J}}{\essinf_{x\in J}w(x)}<\infty,
$$
where $\avg{w}{J}:=\frac{1}{|J|}\int_J w(x)\,dx$ and the
supremum is taken over all bounded intervals $J$. The quantity $[w]_{A_1(\R)}$ is called the $A_1$
characteristic of $w$.

In 1985, Rubio de Francia asked whether the boundedness of
$S^{\cI}$ on $L^2(\R)$ extends to $L^2(w)$ for every weight
$w\in A_1(\R)$, uniformly with respect to $\cI$
(see \cite[(6.4), p.~10]{rubio}).
More precisely, the question is whether for every
$w\in A_1(\R)$ there exists a constant $C_w<\infty$ such that
\begin{equation}\label{eq:conjecture}
\sum_{I\in\cI}\int_{\R}|S_I f(x)|^2w(x)\,dx
\leq C_w\int_{\R}|f(x)|^2w(x)\,dx,
\qquad f\in L^2(\R)\cap L^2(w),
\end{equation}
for every family $\cI$ of intervals with
pairwise disjoint interiors. Whenever \eqref{eq:conjecture} holds for a given family $\cI$, $S^{\cI}$ extends uniquely by continuity to a bounded sublinear operator on $L^2(w)$.

\smallskip

The following theorem answers Rubio de Francia's question
in the negative. In fact, we show that \eqref{eq:conjecture}
fails for an even, continuous weight $w\geq1$ in $A_1(\R)$
even for a fixed family $\cI$ of intervals.

\begin{thm}\label{th:main}
There exist an even, continuous weight $w\in A_1(\R)$
with $w\geq1$ and $[w]_{A_1(\R)}\leq3\e$, a countable
family $\cI$ of pairwise disjoint bounded open intervals
in $\R$, and a function $f\in L^2(\R,w\,dx)$ such that
$$
S^{\cI}f\in L^2(\R)\setminus L^2(\R,w\,dx).
$$
\end{thm}

We also prove a periodic counterpart of Theorem~\ref{th:main}
with an even, essentially unbounded $A_1$ weight on $\T=\R/\Z$
(see Corollary~\ref{cor:single-periodic-weight}).

\smallskip
To put the above result into perspective, we recall some
known estimates for the Rubio de Francia square function
and discuss several related results.
Rubio de Francia's theorem on square functions associated
with arbitrary families of pairwise disjoint intervals
states that
$$
\|S^{\cI}f\|_{L^p(w)}\leq C_{p,w}\|f\|_{L^p(w)}
$$
for $2<p<\infty$ and $w\in A_{p/2}(\R)$, with a constant
$C_{p,w}$ independent of $\cI$
(see \cite[Theorem~6.1]{rubio}).
We recall that, for $s>1$, the Muckenhoupt class $A_s(\R)$
consists of all weights $w$ satisfying
$$
[w]_{A_s(\R)}
:=\sup_J\avg{w}{J}
\left(\avg{w^{-1/(s-1)}}{J}\right)^{s-1}<\infty,
$$
where, as before, the supremum is taken over all bounded
intervals $J$ of positive length.
Thus, $A_1(\R)$ is the natural weight class to consider
at the endpoint $p=2$.
While the unweighted estimate at this endpoint is an
immediate consequence of Plancherel's theorem, the
Fourier projections are in general no longer orthogonal
in $L^2(w)$, and cross terms arise when computing the
squared weighted norm of their sum.

A positive result at the endpoint $p=2$ is available
under the additional assumption that the weight is
radially nonincreasing, i.e., even and nonincreasing
on $(0,\infty)$.
Di Plinio, Fl\'orez-Amatriain, Parissis
and Roncal established \eqref{eq:conjecture} for
radially nonincreasing $A_1$ weights on $\R$
(see \cite[Theorem~E]{dfpr}).
In this connection, we note that the weight constructed
in Theorem~\ref{th:main} is even but not radially
nonincreasing.
Thus, the assumption of radial monotonicity in the
above result cannot be replaced by the weaker
assumption that the weight is even.

In contrast to the strong-type estimate
\eqref{eq:conjecture}, the corresponding weak-type
estimate holds for all $A_1$ weights, as shown by
the author in \cite[Theorem~B(ii), p.~810]{krol}.
More precisely, for every $K\geq1$ there exists a
constant $C(K)<\infty$ such that
$$
\sup_{\lambda>0}\lambda
\left(\int_{\{S^{\cI}f>\lambda\}}w(x)\,dx\right)^{1/2}
\leq C(K)\|f\|_{L^2(w)}
$$
for every weight $w\in A_1(\R)$ with
$[w]_{A_1(\R)}\leq K$ and every $f\in L^2(\R)\cap L^2(w)$,
uniformly with respect to $\cI$.
In particular, this estimate holds for the weight and
the family of intervals constructed in
Theorem~\ref{th:main}.

Quantitative aspects of weighted estimates for
$S^{\cI}$ have subsequently been studied by several
authors.
Garg, Roncal and Shrivastava obtained quantitative
weighted estimates by means of sparse domination
\cite{grs}.
Di Plinio, Fl\'orez-Amatriain, Parissis and Roncal
improved the weak-type estimate by establishing
a pointwise sparse bound
(see \cite[Theorem~A]{dfpr}).
More recently, the two-weight estimate of Gon\c{c}alves
and Lorist yielded a one-weight weak-type estimate
with linear dependence on $[w]_{A_1(\R)}$
(see \cite[Corollary~C]{gl}).

Another conjecture formulated by Rubio de Francia
in \cite[Conjecture~7.2]{rubio} concerns the range
$1<p<2$.
Following the notation of \cite{krol}, for $1<p<2$
we set
$$
S^{\cI}_p f
=\left(\sum_{I\in\cI}|S_I f|^{p'}\right)^{1/p'},
\qquad p'=\frac{p}{p-1}.
$$
Rubio de Francia asked whether $S^{\cI}_p$ is bounded
on $L^p(\R)$ uniformly with respect to $\cI$.
Cowling and Tao answered this question in the negative
\cite{ct}.
For well-distributed families of bounded intervals
in $\R\setminus\{0\}$, Quek established the boundedness
of $S^{\cI}_p$ from $L^p(\R)$ into the Lorentz space
$L^{p,p'}(\R)$, with the optimal second index
(see \cite[Remark~3.2]{quek}).
We recall that a family $\cI$ of pairwise disjoint
intervals is said to be well distributed if, for some
$\kappa>1$, the family of concentric dilates
$\{\kappa I:I\in\cI\}$ has bounded overlap.
For arbitrary families of pairwise disjoint intervals,
the author established the boundedness of $S^{\cI}_p$
from $L^p(w)$ into $L^{p,\infty}(w)$ for every
$w\in A_1(\R)$
(see \cite[Theorem~B(ii)]{krol}).

Rubio de Francia's square function estimates have
important applications to the theory of Fourier
multipliers.
Coifman, Rubio de Francia and Semmes used these
estimates to show that a bounded function $m$ with
uniformly bounded $q$-variation on the intervals
$\pm[2^j,2^{j+1}]$, $j\in\Z$, is an $L^p(\R)$ Fourier
multiplier whenever $2\leq q<\infty$, $1<p<\infty$,
and $|1/p-1/2|<1/q$ (see \cite{crs}).
Here, the $q$-variation of $m$ on an interval $J$
is defined as the supremum of
$\bigl(\sum_{i=1}^N|m(t_i)-m(t_{i-1})|^q\bigr)^{1/q}$
over all finite strictly increasing sequences $t_0,\ldots,t_N$ in $J$.
Weighted multiplier estimates under analogous
variation conditions were obtained by the author
in \cite{krol}.
In particular, for $1<q<2$ and $q\leq p<\infty$,
the corresponding multiplier is bounded on $L^p(w)$
for every $w\in A_{p/q}(\R)$
(see \cite[Theorem~A(i)]{krol}).

Finally, Corollary~\ref{cor:periodic} rules out any uniform
weighted endpoint estimate for the periodic Rubio de Francia
square function with a constant depending only on an upper
bound for the $A_1$ characteristic, even when restricted to continuous and even weights.
In Remark~\ref{rem:berkson}, we relate this consequence
to the estimate stated in \cite[Theorem~5]{berkson}.

In a recent preprint \cite{ss}, Shakhmurov and Shahmurov
also provide a negative answer to Rubio de Francia's
question. For a single family of dyadic intervals in
$(0,1)$ and a single even weight $W\in A_1(\R)$,
they establish unboundedness of the associated square
function on $L^2(W^t)$ for every $t>0$
(see \cite[Theorem~1.1]{ss}).
Both proofs start with a function $g$ and a frequency interval $I$ such that more than half of $\|S_Ig\|_2^2$ lies on an interval disjoint from the support of $g$.
In both constructions, this initial concentration is amplified
by forming products of dilates and recursively grouping
the frequencies of these products.
Shakhmurov and Shahmurov derive an exact pointwise recurrence for
the sum of the squared moduli of the Fourier projections.
They use this recurrence to construct, for each
$\varepsilon,\kappa\in(0,1)$, a function $f$ with $\|f\|_2=1$,
a bounded measurable set $E$, and a finite family $\cI$ of pairwise
disjoint dyadic intervals such that $M\mathbf{1}_E\leq\varepsilon$
on the support of $f$ and $\int_E |S^{\cI}f|^2\,dx>\kappa$.
Here $M$ denotes the uncentered Hardy--Littlewood maximal operator.
They then use powers of $M\mathbf{1}_E$ to construct their weight
\cite[Theorem~1.2 and Sections~4--6]{ss}.

At each finite stage of our periodic construction, the weight itself
is a product of dilates of a single even trigonometric polynomial
$u\geq1$. Lemma~\ref{lem:prod} gives a direct estimate for the
$A_1$ characteristic of this product. With respect to the product
weight, the squared $L^2$ norm of the test polynomial and the sum
of the squared $L^2$ norms of its block projections satisfy the exact
recurrence relations established in Proposition~\ref{prop:bilans}.
The weight $u$, the polynomial $h$, and the frequency block $B$
determine all the coefficients in these relations.
Both constructions also yield unboundedness of the associated square function for a single even weight
on the circle (see Corollary~\ref{cor:single-periodic-weight}
below and \cite[Corollary~9.1]{ss}).

\subsection*{Outline of the construction and organization of the paper}

The proof of Theorem~\ref{th:main} proceeds in two main stages.
In Sections~2--4, we construct periodic weights with uniformly
bounded $A_1$ characteristics and trigonometric polynomials
for which the ratios of the weighted norms of the associated
square functions to those of the polynomials are arbitrarily
large. In Sections~5--6, we combine these examples into a
single counterexample on $\R$.

The advantage of working initially on the circle
$\T=\R/\Z$ is that the integer frequency structure allows
us to exploit the separation of frequencies of products
of suitably chosen dilates of trigonometric polynomials.
This leads to exact recurrence relations for the squared
weighted norms arising in the construction.

The starting point of our construction is the observation
that a single Fourier projection can concentrate a
substantial part of its squared $L^2$ norm on a region
where the original function vanishes and the weight is
large. In Section~2, we first exploit this observation
on $\R$ and then pass to the circle to construct
the data associated with a single Fourier projection.
For each $L\geq2$, Lemma~\ref{lem:seed} provides
trigonometric polynomials $h$ and $u$ on $\T$, with
$\|h\|_{L^2(\T)}=1$ and $u\geq1$, and a block $B\subset\Z$.
Setting $\gamma:=\|S_Bh\|_{L^2(\T)}^2\in (0, 1]$ and
$\mu:=\int_\T u(x)\,dx$, we have
$$
\int_\T |S_Bh|^2u\,dx\geq L\gamma,\qquad
\int_\T |h|^2u\,dx\leq1+\gamma,\qquad
\mu\leq1+\gamma.
$$
Thus, the squared weighted norm of $S_Bh$ is large
relative to its squared unweighted norm, while the
squared weighted norm of $h$ and the mean of $u$
remain close to one if $\gamma$ is small.
However, since $\gamma$ may be small,
these inequalities alone do not ensure a large ratio
of the weighted norms of $S_Bh$ and $h$.

The next step is to amplify the effect obtained for
a single projection by considering products of
$n=\lceil1/\gamma\rceil$ dilates of $h$ and $u$,
namely,
$$
p_n(x)=\prod_{a=0}^{n-1}h(R^a x),\qquad
W_n(x)=\prod_{a=0}^{n-1}u(R^a x),
$$
where $R$ is a sufficiently large integer.
There are two issues to be addressed: controlling
the $A_1$ characteristic of $W_n$ and constructing
a suitable family of frequency intervals associated
with $p_n$.

The first issue is addressed in Section~3.
The estimate in Lemma~\ref{lem:prod} shows that
the $A_1$ characteristic of the product weight
can be controlled in terms of the $A_1$ characteristic
and the mean of the original weight $u$.
In particular, the factor $\mu^{n-1}$ appearing
in that estimate is bounded by $\e$, by the choice
of $n$ and the inequality $\mu\leq1+\gamma$.
A suitable choice of $R$ then yields the uniform
bound for the $A_1$ characteristic
of $W_n$, i.e., $[W_n]_{A_1(\R)}\leq 3\e$.

The main step of the periodic construction is carried
out in Section~4, where we construct a family of
pairwise disjoint frequency intervals associated
with $p_n$.
We choose an integer $D$ such that $B$ and the Fourier
support of $h$ lie in $[-D,D]\cap\Z$. The choice of
$R$ then ensures that each frequency of $p_n$ has a unique
representation
$$
m=\sum_{a=0}^{n-1}d_aR^a,\qquad
d_a\in[-D,D]\cap\Z.
$$
The key idea is to group the frequencies according
to the largest index $a$ for which $d_a\in B$ and
the values of the coefficients $d_{a+1},\ldots,d_{n-1}$.
Within each such group, the coefficient $d_a$ ranges
over $B$, while the coefficients corresponding to
lower powers of $R$ are left unrestricted.
Each group is selected by a single frequency interval,
and the resulting intervals are pairwise disjoint.

This way of grouping the frequencies preserves the
contribution of the cross terms between the frequencies
of $h$ belonging to $B$.
In particular, all frequencies for which $d_{n-1}\in B$
contribute to a single Fourier projection, while each
fixed value of $d_{n-1}$ outside $B$ gives rise to a
translated copy of the family associated with the
remaining factors.

Together with the exact factorization of the weighted
integrals, ensured by the separation of the powers
of $R$, this leads to the recurrence relations
\eqref{eq:rec} in Proposition~\ref{prop:bilans}.
Here $X_r$ denotes the squared weighted norm of the
product polynomial with $r$ factors and $Y_r$ the
sum of the squared weighted norms of its block
projections.
Iterating these relations and using $n\gamma\geq1$,
we obtain
$$
\frac{Y_n}{X_n}\geq\frac{L(1-\e^{-1})}{2}.
$$
Since $L$ can be chosen arbitrarily large, whereas
the $A_1$ characteristic of $W_n$ remains uniformly
bounded, we obtain the desired periodic examples
(Corollary~\ref{cor:periodic}).
At the end of Section~4, we take an infinite convex combination
of the normalized weights and translate the corresponding
frequency blocks to obtain a single weight and a single family
of intervals, thereby providing a negative answer to the
periodic version of Rubio de Francia's question
(see Corollary~\ref{cor:single-periodic-weight}).

In Section~5, we transfer the finite examples of
Corollary~\ref{cor:periodic} to
$\R$ by multiplying the product polynomials by a
Schwartz function with sufficiently small Fourier
support. This allows us to replace the blocks of
integer frequencies by intervals in $\R$ while
preserving the corresponding weighted norms exactly.
We then localize the resulting test functions and
the integrals defining the weighted square function
norms, retaining the required lower bounds.
As a result, each example can be realized using
only a bounded portion of the corresponding
periodic weight.

Finally, in Section~6, we combine these examples
into a single counterexample.
The weight $w$ is constructed on $[0,\infty)$ by
joining translated pieces of the periodic weights,
each normalized to have minimum one and chosen
so that this minimum is attained at both endpoints.
This allows us to preserve the uniform $A_1$ bound
when joining the pieces and extending the resulting
weight to $\R$ by reflection.

The family $\cI$ is obtained by translating the
finite families of frequency intervals into mutually
disjoint regions of $\R$.
The corresponding translations and modulations of
the test functions preserve the localized lower bounds.
For the fixed pair $(w,\cI)$, we thus obtain a sequence
of test functions with unit weighted norm for which
the weighted square function norms are arbitrarily
large, even when restricted to suitable bounded spatial
intervals and finite subfamilies of $\cI$.
An application of the Banach--Steinhaus theorem,
together with Plancherel's theorem, yields a single
function $f\in L^2(w)$ such that
$S^{\cI}f\in L^2(\R)\setminus L^2(w)$.

\section{A Fourier projection onto a block of integers}

%To construct the periodic data of Lemma~\ref{lem:seed}, we first work on $\R$. We choose $F$ supported where the weight equals one and a bounded frequency interval $J$ such that more than half of$\|S_JF\|_2^2$ lies on an interval where the weight attains its maximum. This is possible because $S_J(C_c^\infty((2,3)))$ is dense in the subspace of $L^2(\R)$ with Fourier support in $J$, and we are free to choose $J$ sufficiently wide. We then dilate and periodize these functions and approximate the resulting periodic functions by trigonometric polynomials to obtain \eqref{eq:data}.

We identify the torus $\T=\R/\Z$ with the interval $[0,1)$
equipped with Lebesgue measure $dx$, and each function on $\T$
with its $1$-periodic extension to $\R$.
For $h\in L^1(\T)$, we denote its Fourier coefficients by
$\widehat h(j)$, $j\in\Z$, and for a finite set $B\subset\Z$,
we denote by $S_Bh$ the corresponding Fourier projection, i.e.,
$$
\widehat h(j)=\int_\T h(x)\e^{-2\pi i jx}\,dx,
\qquad
S_Bh(x)=\sum_{j\in B}\widehat h(j)\e^{2\pi i jx}.
$$ 
We call an integer
$k\in\Z$ a frequency of $h$ if $\widehat h(k)\neq 0$.
The set of all frequencies of $h$ is referred to as
its Fourier support.
By a block in $\Z$ we mean a nonempty finite set of
consecutive integers. For a finite or countable family
$\mathcal J$ of pairwise disjoint blocks in $\Z$, we define
the associated periodic square function by
$$
S^{\mathcal J}f(x):=
\left(\sum_{B\in\mathcal J}|S_Bf(x)|^2\right)^{1/2},
\qquad f\in L^2(\T).
$$
A trigonometric polynomial is a finite linear combination
of the functions $x\mapsto\e^{2\pi i jx}$, $j\in\Z$.
We say that a trigonometric polynomial $h$ has degree at most
$D$ if $\widehat h(j)=0$ for all $|j|>D$. A trigonometric polynomial $h$ is called even if $h(-x)=h(x)$ for every $x\in\T$. Equivalently, its Fourier coefficients satisfy $\widehat h(-j)=\widehat h(j)$ for every $j\in\Z$.

%Below, the unweighted norm $\|\cdot\|_2$ of a periodic function is taken on one period with this normalized measure.

%We use the analogous notation $\|\cdot\|_{p,\R}$ and $\|\cdot\|_{p,w,\R}$ for the corresponding norms on $\R$.

%Throughout, a periodic function $h \in L^2(\T)$, we write $\|h\|_2=(\int_0^1|h(x)|^2\,dx)^{1/2}$ for the unweighted $L^2(\T)$ norm of $h$.

By a weight on $\T$ we mean an integrable function which is
positive almost everywhere. For such a weight $u$, we denote
by $[u]_{A_1(\R)}$ the $A_1$ characteristic of its $1$-periodic
extension to $\R$. For $1\leq p<\infty$, we denote by $\|\cdot\|_{p,\T}$
and $\|\cdot\|_{p,u,\T}$ the norms in $L^p(\T)$ and
$L^p(\T,u\,dx)$, respectively.
When no ambiguity arises, we omit $\T$ from the subscripts.
We write $\mathcal S(\R)$ for the Schwartz class.

We fix $\phi\in\mathcal S(\R)$ with $\|\phi\|_{L^2(\R)}=1$
and $\widehat\phi\in C_c^\infty((-1/8,1/8))$.
We also fix a function $\chi\in C_c^\infty(\R)$ satisfying
$0\leq\chi\leq 1$ and $\chi=1$ on $[-1,1]$.

\begin{lem}\label{lem:seed}
For every $L\geq 2$, there exist trigonometric polynomials
$h$ and $u$ and a block $B$ in $\Z$ containing at least two integers such that
$\|h\|_{2,\T}=1$, $u$ is real-valued and even, $u\geq 1$,
and $[u]_{A_1(\R)}\leq 1+\sqrt{2}$. Moreover,
\begin{equation}\label{eq:data}
\begin{gathered}
0<\|S_Bh\|_{2,\T}\leq 1,\\
\|u\|_{1,\T}\leq 1+\|S_Bh\|_{2,\T}^2,\qquad
\|h\|_{2,u,\T}^2\leq 1+\|S_Bh\|_{2,\T}^2,\\
\|S_Bh\|_{2,u,\T}^2\geq L\|S_Bh\|_{2,\T}^2.
\end{gathered}
\end{equation}
\end{lem}

For the trigonometric polynomials $h$ and $u$ and the block
$B$ to be constructed, we use the notation
$$
\gamma:=\|S_Bh\|_2^2,\qquad
\mu:=\|u\|_1,\qquad
E:=\|h\|_{2,u}^2,\qquad
A:=\|S_Bh\|_{2,u}^2.
$$

\begin{proof}
We first carry out an auxiliary construction on $\R$,
which we subsequently transfer to $\T$. 
We set $H:=8L$, $C:=[-H^{-2},H^{-2}]$, and define a
continuous weight $v$ on $\R$ by
$$
v(y):=\max\{1,\min(H,|y|^{-1/2})\}\quad(y\neq 0),
\qquad v(0):=H.
$$
We note that $v=H$ on $C$, $v=1$ outside $[-1,1]$, and
$$
\int_\R(v(y)-1)\,dy
\leq 2\int_0^1(y^{-1/2}-1)\,dy=2.
$$

We first show that $[v]_{A_1(\R)}\leq 1+\sqrt{2}$.
For the weight $a(y):=|y|^{-1/2}$ and an interval
$I=[s,t]$ with $0\leq s<t$, we have
$$
\frac{\avg{a}{I}}{\essinf_I a}
=\frac{2\sqrt{t}}{\sqrt{s}+\sqrt{t}}\leq 2.
$$
For $I=[-s,t]$ with $0\leq s\leq t$ and $t>0$, we have
$$
\frac{\avg{a}{I}}{\essinf_I a}
=\frac{2(\sqrt{s}+\sqrt{t})\sqrt{t}}{s+t}
=\frac{2(1+r)}{1+r^2},
$$
where $r=\sqrt{s/t}\in[0,1]$.
The function $r\mapsto 2(1+r)/(1+r^2)$ attains its maximum
on $[0,1]$ at $r=\sqrt{2}-1$, and the maximum equals
$1+\sqrt{2}$.
Since $a$ is even, these two cases cover all bounded
intervals in $\R$, and hence $[a]_{A_1(\R)}=1+\sqrt{2}$.

Put $\kappa=1+\sqrt{2}$ and $a_H=\min\{a,H\}$. On every bounded
interval $I$ we have
$$
 \avg{a_H}{I}\leq\min\{\avg{a}{I},H\}
 \leq\kappa\min\{\essinf_I a,H\}=\kappa\essinf_I a_H.
$$
To pass to $v=\max\{1,a_H\}$, put $b=\essinf_I a_H$.
Since $v\leq a_H+\max\{1-b,0\}$ almost everywhere on $I$,
$$
 \avg{v}{I}\leq\kappa b+\max\{1-b,0\}
 \leq\kappa\max\{1,b\}=\kappa\essinf_I v.
$$
Thus $[v]_{A_1(\R)}\leq 1+\sqrt{2}$ as claimed.

\smallskip %\emph{A projection concentrated on $C$.}

We choose an integer $s\geq 1$ such that
$\int_{sC}|\phi(y)|^2\,dy\geq 9/10$. We set $G(y):=\sqrt{s}\,\phi(sy)$ and $J:=[-s,s]$.
By a change of variables, we have
$\|G\|_{L^2(\R)}=1$ and
$\int_C|G(y)|^2\,dy\geq 9/10$.
Moreover, since
$\widehat G(\xi)=s^{-1/2}\widehat\phi(\xi/s)$,
we have $\supp\widehat G\subset(-s/8,s/8)\subset J$. We next show that $G$ can be approximated in $L^2(\R)$
by functions of the form $S_JF_0$, where
$F_0\in C_c^\infty((2,3))$. We recall that $v=1$ on $(2,3)$.

We denote by $PW_J$ the closed subspace of $L^2(\R)$
consisting of all functions whose Fourier transforms vanish
almost everywhere outside $J$.
Suppose that $g\in PW_J$ is orthogonal to
$S_J(C_c^\infty((2,3)))$.
Since $S_J$ is the orthogonal projection onto $PW_J$, we have
$\langle g,F_0\rangle=\langle g,S_JF_0\rangle=0$
for every $F_0\in C_c^\infty((2,3))$.
Hence $g=0$ almost everywhere on $(2,3)$. By the Cauchy--Schwarz inequality,
$\|\widehat g\|_{L^1(\R)}
\leq |J|^{1/2}\|\widehat g\|_{L^2(\R)}$.
Since $J$ is bounded, the function
$$
z\longmapsto\int_J\widehat g(\xi)\e^{2\pi i z\xi}\,d\xi
$$
is entire. By the Fourier inversion theorem, its restriction
to $\R$ is a continuous representative of $g$ and therefore
vanishes on $(2,3)$. It follows from the identity theorem
for holomorphic functions that $g=0$.
Consequently, $S_J(C_c^\infty((2,3)))$ is dense in $PW_J$.
Since $G\in PW_J$, the desired approximation is possible.

We choose $F_0\in C_c^\infty((2,3))$ such that
$\|S_JF_0-G\|_{L^2(\R)}<1/20$.
Since $\|G\|_{L^2(\R)}=1$, we have $S_JF_0\neq 0$ and,
in particular, $F_0\neq 0$.
By the triangle inequality and the choice of $G$, we obtain
$$
\frac{\|S_JF_0\|_{L^2(C)}}{\|S_JF_0\|_{L^2(\R)}}
>
\frac{\sqrt{9/10}-1/20}{1+1/20}
>\frac{17}{21}>\frac{1}{\sqrt{2}}.
$$
We set $F:=F_0/\|F_0\|_{L^2(\R)}$ and
$\gamma_0:=\|S_JF\|_{L^2(\R)}^2$.
Since the above ratio is invariant under normalization
and $v=1$ on $\supp F$, we have
\begin{equation}\label{eq:preseed}
0<\gamma_0\leq 1,\qquad
\int_C |S_JF(y)|^2\,dy>\frac{\gamma_0}{2},\qquad
\int_\R |F(y)|^2v(y)\,dy=1.
\end{equation}

\smallskip

We now transfer the above construction to $\T$ by
suitable dilations and periodization. For each integer $m>8$, we define $h_m$ on $[0,1)$ by
$h_m(x):=\sqrt{m}\,F(mx)$ and extend it periodically to $\R$.
We also set
$$
v_m(x):=1+\sum_{\ell\in\Z}\bigl(v(m(x-\ell))-1\bigr),
\qquad B_m:=mJ\cap\Z,
\qquad \gamma_m:=\|S_{B_m}h_m\|_{2,\T}^2.
$$
For each $\ell\in\Z$, the function $v(m(\cdot-\ell))-1$
is supported in $[\ell-1/m,\ell+1/m]$.
On $[0,1)$, the function $h_m$ is supported in $(2/m,3/m)$,
where $v_m=1$. Consequently,
$$
\|h_m\|_{2,v_m,\T}^2
=\|h_m\|_{2,\T}^2
=\|F\|_{L^2(\R)}^2=1,
$$
and
$$
\mu_m:=\|v_m\|_{1,\T}
=1+\frac{1}{m}\int_\R(v(y)-1)\,dy
\leq 1+\frac{2}{m}.
$$

We next show that $[v_m]_{A_1(\R)}\leq\kappa$.
The distance between the supports of any two consecutive
summands in the definition of $v_m-1$ is at least
$1-2/m>1/2$. Thus, on any interval $I$ of length
$t<1/2$, the weight $v_m$ either equals one or coincides
with a translate of $v(m\,\cdot)$.
Since the $A_1$ characteristic is invariant under
translations and dilations, we have
$\avg{v_m}{I}\leq\kappa\essinf_I v_m$.

For an interval $I$ of length $t\geq 1/2$, the integers
$\ell$ for which $[\ell-1/m,\ell+1/m]$ intersects $I$
lie in an interval of length $t+2/m$.
Hence there are at most $t+2/m+1\leq t+2$ such integers.
Since
$\int_\R(v(m(x-\ell))-1)\,dx\leq 2/m$,
we obtain
$$
\avg{v_m}{I}
\leq 1+\frac{2(t+2)}{mt}
=1+\frac{2}{m}\left(1+\frac{2}{t}\right)
\leq 1+\frac{10}{m}
<1+\sqrt{2}.
$$
Since $v_m\geq 1$, it follows that
$\avg{v_m}{I}\leq\kappa\essinf_I v_m$.
Combining the two cases, we conclude that
$[v_m]_{A_1(\R)}\leq\kappa$.

By a change of variables, we have
$\widehat h_m(j)=m^{-1/2}\widehat F(j/m)$ for every $j\in\Z$.
Using Parseval's identity on $\T$, the convergence of Riemann
sums on $J$, and Plancherel's theorem on $\R$, we obtain
$$
\gamma_m=\frac{1}{m}\sum_{j\in B_m}|\widehat F(j/m)|^2
\longrightarrow\int_J|\widehat F(\xi)|^2\,d\xi=\gamma_0
$$
as $m\to\infty$.

Moreover, for every $y\in\R$, we have
$$
m^{-1/2}(S_{B_m}h_m)(y/m)
=\frac{1}{m}\sum_{j\in B_m}
\widehat F(j/m)\e^{2\pi i(j/m)y}
\longrightarrow (S_JF)(y).
$$
Since the function $(\xi,y)\mapsto
\widehat F(\xi)\e^{2\pi i\xi y}$ is uniformly continuous
on $J\times C$, the above convergence is uniform on $C$.
Consequently, by a change of variables, we obtain
$$
\int_{C/m}|S_{B_m}h_m(x)|^2\,dx
=\int_C|m^{-1/2}(S_{B_m}h_m)(y/m)|^2\,dy
\longrightarrow\int_C|S_JF(y)|^2\,dy>\frac{\gamma_0}{2}.
$$
Since $\gamma_0>0$, we can choose an integer $m>8$ such that
\begin{equation}\label{eq:m}
\frac34\gamma_0\leq\gamma_m\leq\frac54\gamma_0,\qquad
\int_{C/m}|S_{B_m}h_m(x)|^2\,dx\geq\frac7{16}\gamma_0,
\qquad
\frac2m\leq\frac3{16}\gamma_0.
\end{equation}
Combining these inequalities with the above estimate for
$\mu_m$, we obtain
$\mu_m-1\leq\gamma_m/4$ and
$$
\int_{C/m}|S_{B_m}h_m(x)|^2\,dx
\geq\frac7{20}\gamma_m>\frac13\gamma_m.
$$
Since $v_m=H$ on $C/m$, it follows that
$$
\|S_{B_m}h_m\|_{2,v_m,\T}^2
\geq H\int_{C/m}|S_{B_m}h_m(x)|^2\,dx
\geq\frac{H}{3}\gamma_m.
$$

We now approximate $h_m$ and $v_m$ by trigonometric
polynomials to obtain the required polynomials $h$ and $u$. We fix $B:=B_m$. For an integer $P\geq 1$, we denote by $K_P$ the Fej\'er
kernel on $\T$, i.e.,
$$
K_P(x)=\frac{1}{P}
\left|\sum_{\nu=0}^{P-1}\e^{2\pi i\nu x}\right|^2.
$$
We recall that $K_P$ is an even, nonnegative trigonometric
polynomial of degree $P-1$ and that
$\int_\T K_P(x)\,dx=1$.
Outside any neighbourhood of zero in $\T$, the geometric
sum in the definition of $K_P$ is uniformly bounded with
respect to $P$. Consequently, for every neighbourhood
$U$ of zero in $\T$, we have
$\int_{\T\setminus U}K_P(x)\,dx\to 0$ as $P\to\infty$. 
Since $v_m$ is continuous on $\T$, these properties yield
$\|K_P*v_m-v_m\|_\infty\to 0$.
We choose $P$ sufficiently large that the trigonometric
polynomial $u:=K_P*v_m$ satisfies
$\|u-v_m\|_\infty<\gamma_m/8$, and set $K:=K_P$. 
Since $v_m$ and $K$ are real-valued and even, so is $u$.
Moreover, since $v_m\geq 1$ and $K$ is nonnegative with
integral one, we have $u\geq 1$ and $\mu=\mu_m$.
We next show that $[u]_{A_1(\R)}\leq\kappa$.
For every bounded interval $I\subset\R$ and every $x\in I$,
the continuity of $v_m$ and the estimate
$[v_m]_{A_1(\R)}\leq\kappa$ imply that
$\avg{v_m(\cdot-t)}{I}\leq\kappa v_m(x-t)$
for every $t\in\R$.
Integrating this inequality against $K$, we obtain
$$
\avg{u}{I}
=\int_\T K(t)\avg{v_m(\cdot-t)}{I}\,dt
\leq\kappa\int_\T K(t)v_m(x-t)\,dt
=\kappa u(x).
$$
Hence $[u]_{A_1(\R)}\leq\kappa$.

For each integer $D\geq 1$, we set
$h_{m,D}:=S_{[-D,D]\cap\Z}h_m$.
As $D\to\infty$, the polynomials $h_{m,D}$ converge to
$h_m$ in $L^2(\T)$ and, since $u$ is bounded, also in
$L^2(\T,u\,dx)$.
Moreover, $\|h_{m,D}\|_{2,\T}\to\|h_m\|_{2,\T}=1$,
so the normalized polynomials
$h_{m,D}/\|h_{m,D}\|_{2,\T}$ also converge to $h_m$
in $L^2(\T,u\,dx)$.
Since $v_m=1$ on $\supp h_m$ and
$\|u-v_m\|_\infty<\gamma_m/8$, we have
$\|h_m\|_{2,u,\T}^2\leq 1+\gamma_m/8$.
We therefore choose $D$ sufficiently large that
$B\subset[-D,D]\cap\Z$, $\|h_{m,D}\|_{2,\T}>0$, and
\begin{equation}\label{eq:D}
h:=\frac{h_{m,D}}{\|h_{m,D}\|_{2,\T}},
\qquad
\|h\|_{2,u,\T}^2\leq 1+\frac{\gamma_m}{2}.
\end{equation}
Since $S_Bh_{m,D}=S_Bh_m$ and
$\|h_{m,D}\|_{2,\T}\leq\|h_m\|_{2,\T}=1$, we obtain
$\gamma=\gamma_m/\|h_{m,D}\|_{2,\T}^2\geq\gamma_m>0$.
Moreover, $\gamma\leq\|h\|_{2,\T}^2=1$.

The normalization of $h_{m,D}$ does not affect the ratio
of the squared weighted and unweighted norms of its
projection onto $B$. Thus,
$$
\begin{aligned}
\frac{A}{\gamma}
&=\frac{\|S_Bh_m\|_{2,u,\T}^2}{\gamma_m}\\
&\geq\frac{\|S_Bh_m\|_{2,v_m,\T}^2}{\gamma_m}
-\|u-v_m\|_\infty\\
&\geq\frac{H}{3}-\frac{\gamma_m}{8}>L,
\end{aligned}
$$
where the last inequality follows from $H=8L$,
$L\geq 2$, and $\gamma_m\leq 1$.
Finally, we have
$E\leq 1+\gamma_m/2\leq 1+\gamma$ and
$\mu=\mu_m\leq 1+\gamma_m/4\leq 1+\gamma$.
This completes the proof.
\end{proof}

\section[The A1 characteristic of the product weight]{The \texorpdfstring{$A_1$}{A1} characteristic of the product weight}

In this section, we estimate the $A_1$ characteristic of
the product weight
$W_{n,R,u}=\prod_{a=0}^{n-1}u(R^a\cdot)$
associated with a trigonometric polynomial $u\geq 1$.
The main point of the following lemma is that, for sufficiently
large integers $R$, the $A_1$ characteristic of this product
is bounded by a constant arbitrarily close to
$[u]_{A_1(\R)}$ times $\|u\|_{1,\T}^{n-1}$, with the choice
of $R$ independent of $n$.
This will allow us to control the $A_1$ characteristics of
product weights with a large number of factors, provided
that the mean of $u$ is sufficiently close to one.

\begin{lem}\label{lem:prod}
Let $u\geq 1$ be a trigonometric polynomial of degree at most
$q$, and set $M:=\|(\log u)'\|_\infty$.
For integers $n\geq 1$ and $R>\max\{2,q\}$, the weight
$$
W(x):=W_{n,R,u}(x):=\prod_{a=0}^{n-1}u(R^a x)
$$
satisfies
\begin{equation}\label{eq:prod}
[W]_{A_1(\R)}
\leq \e^{2M/\sqrt R+M/R}\|u\|_{1,\T}^{n-1}
\left([u]_{A_1(\R)}+\frac{2\|u\|_\infty}{\sqrt R}\right).
\end{equation}
\end{lem}

\begin{proof}
The idea of the proof is to decompose the product into
three parts, according to the length of the interval
under consideration and the dilation factors $R^a$.
The product of the slowly varying factors is controlled
by its logarithmic oscillation, whereas the product of
the rapidly oscillating factors is controlled by its
mean over one period. The separation of frequencies
ensures that this mean is exactly the product of the
means of the individual factors. Thus, we need to apply the $A_1$ condition on $u$ directly to at most one factor of the product.

For a real-valued continuous function $\psi$ on $\R$ and
a bounded interval $I$, we denote by
$\operatorname{osc}_I\psi:=\sup_I\psi-\inf_I\psi$
the oscillation of $\psi$ on $I$. We fix a bounded interval $I$ and set $t:=|I|$. By the mean value theorem, we have
$\operatorname{osc}_I\log u(R^a\cdot)\leq MtR^a$. 
Since $R>2$, we have
$$
\sum_{\substack{0\leq a<n\\ tR^a<R^{-1/2}}}
\operatorname{osc}_I\log u(R^a\cdot)
\leq Mt
\sum_{\substack{0\leq a<n\\ tR^a<R^{-1/2}}}R^a
\leq \frac{2M}{\sqrt R}.
$$
Indeed, if the set of indices in the above sums is nonempty
and $b$ is its largest element, then
$t\sum_{a=0}^b R^a\leq tR^b/(1-R^{-1})\leq 2/\sqrt R$.
In particular, if $tR^a<R^{-1/2}$ for every
$a\in\{0,\ldots,n-1\}$, we obtain
$$
\frac{\avg{W}{I}}{\inf_I W}
\leq\frac{\sup_I W}{\inf_I W}
=\e^{\operatorname{osc}_I\log W}
\leq\e^{2M/\sqrt R}.
$$
Since $[u]_{A_1(\R)}\geq 1$ and $\|u\|_{1,\T}\geq 1$,
this yields the desired bound for such intervals.

Otherwise, we denote by $j$ the smallest index in
$\{0,\ldots,n-1\}$ for which $tR^j\geq R^{-1/2}$.
We write $W=Vu_jS$, where
$$
V(x):=\prod_{a=0}^{j-1}u(R^a x),\qquad
u_j(x):=u(R^j x),\qquad
S(x):=\prod_{a=j+1}^{n-1}u(R^a x),
$$
with the convention that an empty product equals one.
By the preceding estimate,
$$
\frac{\sup_I V}{\inf_I V}
\leq\e^{2M/\sqrt R}.
$$

We set $d:=R^{-(j+1)}$ and $N:=n-1-j$. 
Since $R^a d$ is an integer for every $a>j$, the function
$S$ is $d$-periodic. In particular, its average over an
interval of length $d$ is independent of the location
of the interval.
For $C_\ell:=[\ell d,(\ell+1)d]$, $\ell\in\Z$, the
substitution $x=d(\ell+y)$ and the periodicity of $u$ give
$$
\frac{1}{d}\int_{C_\ell}S(x)\,dx
=\int_0^1\prod_{b=0}^{N-1}u(R^b y)\,dy
=\|u\|_{1,\T}^N.
$$
To justify the second equality, we first assume that $N\geq 1$.
Since $u$ is a trigonometric polynomial of degree at most $q$,
we have
$$
u(y)=\sum_{|k|\leq q}\widehat u(k)\e^{2\pi i ky}.
$$
Consequently,
$$
\prod_{b=0}^{N-1}u(R^b y)
=
\sum_{\substack{k_0,\ldots,k_{N-1}\in\Z\\
                 |k_0|,\ldots,|k_{N-1}|\leq q}}
\left(\prod_{b=0}^{N-1}\widehat u(k_b)\right)
\e^{2\pi i y\sum_{b=0}^{N-1}k_bR^b}.
$$
By orthogonality of the exponential functions on $\T$,
only the terms corresponding to
$$
k_0+Rk_1+\cdots+R^{N-1}k_{N-1}=0
$$
contribute to the integral over $[0,1]$.
Reducing this identity modulo $R$, we see that $R$ divides
$k_0$. Since $|k_0|\leq q<R$, we have $k_0=0$.
Dividing the identity by $R$ and repeating the argument,
we conclude that $k_b=0$ for every $b\in\{0,\ldots,N-1\}$.
Thus,
$$
\int_0^1\prod_{b=0}^{N-1}u(R^b y)\,dy
=\widehat u(0)^N = \|u\|_{1,\T}^N.
$$
For $N=0$, the same equality holds by our convention
concerning empty products.

We denote by $I^+$ the smallest closed interval with
endpoints in $d\Z$ containing $I$.
We note that $|I^+\setminus I|\leq 2d$.
For each interval $C_\ell$ contained in $I^+$, we have
$\operatorname{osc}_{C_\ell}\log u_j\leq MR^jd=M/R$,
and hence
$\sup_{C_\ell}u_j\leq\e^{M/R}\inf_{C_\ell}u_j$.
It follows that
$$
\begin{aligned}
\int_{C_\ell}u_j(x)S(x)\,dx
&\leq(\sup_{C_\ell}u_j)d \|u\|_{1,\T}^N\\
&\leq\e^{M/R}\|u\|_{1,\T}^N\int_{C_\ell}u_j(x)\,dx.
\end{aligned}
$$
Summing over all such intervals $C_\ell$ and using
$|I^+\setminus I|\leq 2d$, we obtain
$$
\begin{aligned}
\int_I u_j(x)S(x)\,dx
&\leq\e^{M/R} \|u\|_{1,\T}^N
\left(\int_I u_j(x)\,dx+2d\|u\|_\infty\right)\\
&\leq\e^{M/R} \|u\|_{1,\T}^N
\left(t[u]_{A_1(\R)}\inf_I u_j
      +2d\|u\|_\infty\right).
\end{aligned}
$$
Here, the last inequality follows from the invariance
of the $A_1$ characteristic under dilations.

Since $S\geq 1$, we have
$\inf_I W\geq(\inf_I V)(\inf_I u_j)$.
Combining this with the above estimates, we obtain
$$
\begin{aligned}
\frac{\avg{W}{I}}{\inf_I W}
&\leq
\frac{\sup_I V}{\inf_I V}
\frac{1}{t\inf_I u_j}\int_I u_j(x)S(x)\,dx\\
&\leq\e^{2M/\sqrt R+M/R}\|u\|_{1,\T}^N
\left([u]_{A_1(\R)}
+\frac{2d\|u\|_\infty}{t\inf_I u_j}\right).
\end{aligned}
$$
By the choice of $j$, we have
$d/t=1/(RtR^j)\leq R^{-1/2}$.
Moreover, $\inf_I u_j\geq 1$ and, since $\|u\|_{1,\T}\geq 1$,
we have $\|u\|_{1,\T}^N\leq \|u\|_{1,\T}^{n-1}$.
Consequently,
$$
\frac{\avg{W}{I}}{\inf_I W}
\leq\e^{2M/\sqrt R+M/R}\|u\|_{1,\T}^{n-1}
\left([u]_{A_1(\R)}+\frac{2\|u\|_\infty}{\sqrt R}\right).
$$
Taking the supremum over all bounded intervals $I$
yields \eqref{eq:prod}.
\end{proof}

\section{A finite family of frequency intervals and an exact recurrence}\label{sec:periodic-construction}

In this section, we carry out the main step towards
a negative answer to Rubio de Francia's question.
Combining the constructions of the preceding two sections,
we obtain periodic examples for which the ratio of the
weighted norm of the square function to that of the
underlying trigonometric polynomial is arbitrarily large,
while the $A_1$ characteristics of the weights remain
uniformly bounded. The weights in these finite examples depend on
$L$. At the end of the section, we combine the examples to obtain
a single periodic weight and a single family of blocks.
For each fixed bounded periodic weight $W\geq1$, Parseval's
identity gives $\|S^{\mathcal J}f\|_{2,W,\T}
\leq\|W\|_\infty^{1/2}\|f\|_{2,W,\T}$, uniformly
over families $\mathcal J$ of pairwise disjoint blocks.

Before stating the main result of this section, we introduce
some notation and make several auxiliary observations
concerning the product polynomials and the associated
families of frequency intervals.

For a fixed $L\geq 2$, we take the trigonometric polynomials
$h=h_L$ and $u=u_L$ and the block $B=B_L$ in $\Z$ constructed
in the proof of Lemma~\ref{lem:seed}. We set
$$
\gamma:=\|S_Bh\|_{2,\T}^2,\qquad
\mu:=\|u\|_{1,\T},\qquad
E:=\|h\|_{2,u,\T}^2,\qquad
A:=\|S_Bh\|_{2,u,\T}^2.
$$
Thus, by Lemma~\ref{lem:seed},
$$
0<\gamma\leq 1,\qquad
\mu\leq 1+\gamma,\qquad
E\leq 1+\gamma,\qquad
A\geq L\gamma.
$$
We choose $n:=\lceil 1/\gamma\rceil$ and an integer $D\geq 1$
such that both $B$ and the Fourier support of $h$ are
contained in $\mathcal D:=[-D,D]\cap\Z$.

We denote by $q$ the degree of $u$ and set
$M:=\|(\log u)'\|_\infty$.
We choose the dilation parameter $R$ by setting
\begin{equation}\label{eq:R}
R:=\left\lceil
\max\left\{4D+q+3,\;
10^4(1+M+\|u\|_\infty)^2\right\}
\right\rceil.
\end{equation}
The second term in the maximum ensures that
$M/\sqrt R\leq 1/100$ and
$\|u\|_\infty/\sqrt R\leq 1/100$.
Since $[u]_{A_1(\R)}\leq 1+\sqrt{2}<5/2$, we obtain
$$
\e^{2M/\sqrt R+M/R}
\left([u]_{A_1(\R)}+\frac{2\|u\|_\infty}{\sqrt R}\right)
\leq\frac{5/2+1/50}{1-3/100}<3,
$$
where we have used the inequality
$\e^x\leq(1-x)^{-1}$ for $0\leq x<1$.
Moreover, since $n-1<1/\gamma$ and $\mu\leq 1+\gamma$,
we have
$\mu^{n-1}\leq(1+\gamma)^{n-1}\leq\e$.
Consequently, Lemma~\ref{lem:prod} yields
\begin{equation}\label{eq:K}
[W_{n,R,u}]_{A_1(\R)}\leq 3\mu^{n-1}\leq 3\e.
\end{equation}

For $0\leq r\leq n$, we set
$$
p_r(x):=\prod_{a=0}^{r-1}h(R^a x),\qquad
W_r(x):=\prod_{a=0}^{r-1}u(R^a x),\qquad
T_r:=D\sum_{a=0}^{r-1}R^a.
$$
In particular, $p_0=W_0=1$, $T_0=0$, and
$W_n=W_{n,R,u}$.

Expanding the factors in the definition of $p_r$, we obtain
$$
p_r(x)=
\sum_{(d_0,\ldots,d_{r-1})\in\mathcal D^r}
\left(\prod_{a=0}^{r-1}\widehat h(d_a)\right)
\e^{2\pi i x\sum_{a=0}^{r-1}d_aR^a}.
$$
Thus, every frequency $m$ of $p_r$ admits a representation
$$
m=\sum_{a=0}^{r-1}d_aR^a,\qquad d_a\in\mathcal D,
$$
and satisfies $|m|\leq T_r$. In contrast to the argument used in the proof of Lemma~\ref{lem:prod}, here we need the uniqueness of
the representation of every frequency, rather than
just that of the zero frequency. This is ensured by
the condition $R>2D$.
Indeed, if two representations of $m$ have coefficients
$d_a$ and $\widetilde d_a$, respectively, then reduction
modulo $R$ gives $d_0=\widetilde d_0$, since
$|d_0-\widetilde d_0|\leq 2D<R$. Subtracting the common coefficient and dividing by $R$, we obtain, by repeating the argument, $d_a=\widetilde d_a$ for all $a\in\{0,\ldots,r-1\}$.

\smallskip

We next construct, recursively in $r$, a family
$\mathcal B_r$ of pairwise disjoint frequency intervals
in $\R$.
The construction is based on grouping the frequencies
of $p_r$ according to the largest index $a$ for which
$d_a\in B$ and the values of the coefficients
$d_{a+1},\ldots,d_{r-1}$.
The frequencies for which none of the coefficients
belongs to $B$ are omitted.

We set $\mathcal B_0:=\varnothing$ and write
$B=[b_-,b_+]\cap\Z$, where $b_-,b_+\in\Z$
and $b_-<b_+$. For $1\leq r\leq n$, we set $\lambda:=R^{r-1}$.
If $d_{r-1}=d$, then the corresponding frequency of $p_r$
is of the form $d\lambda+m'$, where $|m'|\leq T_{r-1}$,
and hence belongs to the interval
$$
[d\lambda-T_{r-1},d\lambda+T_{r-1}].
$$
The intervals corresponding to successive values of $d$
are separated by a distance of $\lambda-2T_{r-1}\geq 1$.
Indeed, by the choice of $R$, we have
$$
2T_{r-1}=2D\frac{\lambda-1}{R-1}<\lambda,
$$
and both $\lambda$ and $2T_{r-1}$ are integers.

We define $\mathcal B_r$ to consist of the interval
\begin{equation}\label{eq:stop}
[b_-\lambda-T_{r-1},\,b_+\lambda+T_{r-1}]
\end{equation}
and all the intervals of the form
\begin{equation}\label{eq:cont}
d\lambda+J',\qquad
d\in\mathcal D\setminus B,\quad J'\in\mathcal B_{r-1}.
\end{equation}
Since $B$ is a block, the interval in \eqref{eq:stop}
contains precisely those frequencies of $p_r$ for which
$d_{r-1}\in B$.
For each $d\in\mathcal D\setminus B$, the translation
by $d\lambda$ places a copy of $\mathcal B_{r-1}$ inside
the interval
$[d\lambda-T_{r-1},d\lambda+T_{r-1}]$.

We note that all the intervals in $\mathcal B_r$ are
contained in $[-T_r,T_r]$, since
$T_r=D\lambda+T_{r-1}$.
Moreover, the intervals in \eqref{eq:stop} and
\eqref{eq:cont} have nonempty interiors.
Distinct intervals within the same translated copy of
$\mathcal B_{r-1}$ retain their previous separation,
whereas intervals belonging to different copies are
separated by a distance of at least one.
Since $B$ consists of consecutive integers, the interval
in \eqref{eq:stop} is also separated from every interval
in \eqref{eq:cont} by a distance of at least
$\lambda-2T_{r-1}\geq 1$.
Thus, by induction, any two distinct intervals in
$\mathcal B_r$ are separated by a distance of at least one.

It also follows by induction that a frequency of $p_r$
belongs to one of the intervals in $\mathcal B_r$ if and
only if at least one of the coefficients in its
representation belongs to $B$.

The separation of frequencies resulting from our choice
of $R$ allows us to compute exactly the weighted norms
of $p_r$ and its Fourier projections associated with
the intervals in $\mathcal B_r$ in terms of the
corresponding quantities at the preceding stage of
the construction. This leads to the following recurrence
relations.

\begin{prop}\label{prop:bilans}
For $0\leq r\leq n$, we set
$$
X_r:=\|p_r\|_{2,W_r,\T}^2,\qquad
Y_r:=\sum_{J'\in\mathcal B_r}
\|S_{J'\cap\Z}\,p_r\|_{2,W_r,\T}^2.
$$
Then $X_0=1$, $Y_0=0$, and the following recurrence
relations hold for $1\leq r\leq n$:
\begin{equation}\label{eq:rec}
X_r=EX_{r-1},\qquad
Y_r=AX_{r-1}+\mu(1-\gamma)Y_{r-1},
\end{equation}
where
$$
E=\|h\|_{2,u,\T}^2,\qquad
A=\|S_Bh\|_{2,u,\T}^2,\qquad
\mu=\|u\|_{1,\T},\qquad
\gamma=\|S_Bh\|_{2,\T}^2.
$$
\end{prop}

\medskip

\begin{proof}
The initial values follow immediately from $p_0=W_0=1$
and $\mathcal B_0=\varnothing$.

We fix $r\in\{1,\ldots,n\}$ and, as above, set
$\lambda:=R^{r-1}$.
Expanding the last factor in the definition of $p_r$,
we obtain
$$
p_r(x)=h(\lambda x)p_{r-1}(x)
=\sum_{d\in\mathcal D}\widehat h(d)
\e^{2\pi i d\lambda x}p_{r-1}(x).
$$
By the separation of frequencies established above,
the Fourier projection associated with the interval
in \eqref{eq:stop} retains precisely the summands
corresponding to $d\in B$, and hence is given by
$$
(S_Bh)(\lambda x)p_{r-1}(x).
$$
Similarly, for $d\in\mathcal D\setminus B$ and
$J'\in\mathcal B_{r-1}$, the Fourier projection
associated with the interval $d\lambda+J'$ in
\eqref{eq:cont} is given by
$$
\widehat h(d)\e^{2\pi i d\lambda x}
(S_{J'\cap\Z}p_{r-1})(x).
$$

We next establish an identity that allows us to compute
the weighted norms of these projections.
For $g=p_{r-1}$ or $g=S_{J'\cap\Z}p_{r-1}$ with
$J'\in\mathcal B_{r-1}$, the Fourier support of $g$
is contained in $[-T_{r-1},T_{r-1}]\cap\Z$.
Consequently, the degree of $|g|^2$ is at most
$2T_{r-1}$.
On the other hand, the degree of $W_{r-1}$ is at most
$q\sum_{a=0}^{r-2}R^a$.
It follows that
$$
\deg(W_{r-1}|g|^2)
\leq(q+2D)\sum_{a=0}^{r-2}R^a
=(q+2D)\frac{\lambda-1}{R-1}
<\lambda,
$$
where the last inequality follows from \eqref{eq:R}.

Let $\varphi$ be a trigonometric polynomial.
The Fourier expansion of $\varphi(\lambda\cdot)$
contains only frequencies of the form $\lambda j$,
$j\in\Z$, whereas all the frequencies $m$ of
$W_{r-1}|g|^2$ satisfy $|m|<\lambda$.
Since the identity $m+\lambda j=0$ under these
conditions implies that $m=j=0$, the constant Fourier
coefficient of the product
$W_{r-1}|g|^2\varphi(\lambda\cdot)$
is the product of the constant Fourier coefficients
of its two factors. Thus,
\begin{equation}\label{eq:factorization}
\int_\T W_{r-1}(x)|g(x)|^2\varphi(\lambda x)\,dx
=
\left(\int_\T W_{r-1}|g|^2\,dx\right)
\left(\int_\T\varphi\,dx\right).
\end{equation}

Since $W_r=W_{r-1}u(\lambda\cdot)$ and
$p_r=h(\lambda\cdot)p_{r-1}$, applying
\eqref{eq:factorization} with $g=p_{r-1}$ and
$\varphi=u|h|^2$, we obtain
$$
\begin{aligned}
X_r
&=\int_\T W_{r-1}(x)|p_{r-1}(x)|^2
u(\lambda x)|h(\lambda x)|^2\,dx\\
&=X_{r-1}\|h\|_{2,u,\T}^2
=EX_{r-1}.
\end{aligned}
$$

To compute $Y_r$, we first consider the contribution
of the interval in \eqref{eq:stop}.
Applying \eqref{eq:factorization} with $g=p_{r-1}$
and $\varphi=u|S_Bh|^2$, we obtain
$$
\|(S_Bh)(\lambda\cdot)p_{r-1}\|_{2,W_r,\T}^2
=X_{r-1}\|S_Bh\|_{2,u,\T}^2
=AX_{r-1}.
$$
For each $d\in\mathcal D\setminus B$ and
$J'\in\mathcal B_{r-1}$, applying
\eqref{eq:factorization} with
$g=S_{J'\cap\Z}p_{r-1}$ and $\varphi=u$, we obtain
$$
\begin{aligned}
\|S_{(d\lambda+J')\cap\Z}p_r\|_{2,W_r,\T}^2
&=|\widehat h(d)|^2
\int_\T W_{r-1}(x)
|(S_{J'\cap\Z}p_{r-1})(x)|^2u(\lambda x)\,dx\\
&=\mu|\widehat h(d)|^2
\|S_{J'\cap\Z}p_{r-1}\|_{2,W_{r-1},\T}^2.
\end{aligned}
$$
Summing over all $J'\in\mathcal B_{r-1}$ and
$d\in\mathcal D\setminus B$, we conclude that the
total contribution of the intervals in \eqref{eq:cont}
to $Y_r$ is
$$
\mu Y_{r-1}
\sum_{d\in\mathcal D\setminus B}|\widehat h(d)|^2.
$$
By Parseval's identity and the normalization of $h$,
we have
$$
\sum_{d\in\mathcal D\setminus B}|\widehat h(d)|^2
=\|h\|_{2,\T}^2-\|S_Bh\|_{2,\T}^2
=1-\gamma.
$$
Adding the contributions of the intervals in
\eqref{eq:stop} and \eqref{eq:cont}, we obtain
$$
Y_r=AX_{r-1}+\mu(1-\gamma)Y_{r-1},
$$
which completes the proof.
\end{proof}

As a consequence of Proposition~\ref{prop:bilans}
and the estimate \eqref{eq:K}, we obtain the following
result.

\begin{cor}\label{cor:periodic}
For every $L\geq 2$, there exist a nonzero trigonometric
polynomial $p$, an even trigonometric polynomial $W\geq1$, 
and a finite family $\mathcal B$ of compact intervals
in $\R$ with integer endpoints, any two distinct
members of which are separated by a distance of at
least one, such that
$$
[W]_{A_1(\R)}\leq 3\e
$$
and
\begin{equation}\label{eq:stage}
\sum_{J\in\mathcal B}
\|S_{J\cap\Z}\,p\|_{2,W,\T}^2
\geq\frac L2(1-\e^{-1})\|p\|_{2,W,\T}^2.
\end{equation}
\end{cor}

\begin{proof}
We take $p=p_n$, $W=W_n$, and $\mathcal B=\mathcal B_n$
as constructed above. Since $u$ is even, so is the product weight $W$.
The estimate for the $A_1$ characteristic of $W$
follows from \eqref{eq:K}. By Proposition~\ref{prop:bilans},
we have $X_r=E^r>0$, so $p$ is nonzero.
Dividing the second recurrence relation in \eqref{eq:rec}
by $X_r$, we obtain
$$
\frac{Y_r}{X_r}
=\frac{A}{E}
+\frac{\mu(1-\gamma)}{E}\frac{Y_{r-1}}{X_{r-1}}.
$$
Iterating this identity and using $Y_0=0$, we obtain
$$
\begin{aligned}
\frac{Y_n}{X_n}
&=\frac{A}{E}\sum_{j=0}^{n-1}
\left(\frac{\mu(1-\gamma)}{E}\right)^j\\
&\geq\frac{L\gamma}{1+\gamma}
\sum_{j=0}^{n-1}
\left(\frac{1-\gamma}{1+\gamma}\right)^j\\
&=\frac L2\left(1-
\left(\frac{1-\gamma}{1+\gamma}\right)^n\right)
\geq\frac L2(1-\e^{-1}).
\end{aligned}
$$
Here, the first inequality follows from
$A\geq L\gamma$, $E\leq 1+\gamma$, and $\mu\geq 1$,
whereas the last one follows from
$(1-\gamma)/(1+\gamma)\leq 1-\gamma\leq\e^{-\gamma}$
and $n\gamma\geq 1$.
This proves \eqref{eq:stage}.
\end{proof}

\begin{rem}\label{rem:berkson}
Corollary~\ref{cor:periodic} rules out any uniform weighted
endpoint estimate for the periodic Rubio de Francia square
function with a constant depending only on an upper bound
$C$ for the $A_1$ characteristic, even for $C=3\e$ and under
the additional assumptions of continuity and evenness of
the weights. In particular, this applies to the estimate
with constant $4\sqrt C$ asserted in
\cite[Theorem~5]{berkson} (see also \cite[(2.28)--(2.29)]{berkson}).
Indeed, the change of variables $t=2\pi x$ reduces the
$2\pi$-periodic setting considered there to our setting,
preserving both the $A_1$ characteristic and the quotient
of the corresponding weighted norms.
\end{rem}

By taking an infinite convex combination of the weights from
Corollary~\ref{cor:periodic} and translating the corresponding
families of blocks, we obtain the following periodic counterpart
of Theorem~\ref{th:main}.

\begin{cor}\label{cor:single-periodic-weight}
There exist an even, $1$-periodic weight $w\in A_1(\R)$
with $w\geq1$ and $[w]_{A_1(\R)}\leq3\e$, a countable family
$\mathcal J$ of pairwise disjoint blocks in $\Z$, and a function
$f\in L^2(\T,w\,dx)$ such that
$$
S^{\mathcal J}f\in L^2(\T)\setminus L^2(\T,w\,dx).
$$
\end{cor}

\begin{proof}
We set $K:=3\e$. Given $H>0$, we choose $L\geq2$ in
Corollary~\ref{cor:periodic} so that $L(1-\e^{-1})/2\geq H$.
We divide the resulting weight by its minimum and normalize the
test polynomial in the corresponding weighted norm. We denote
the normalized weight and polynomial by $V$ and $p$, respectively,
and write $\mathcal B$ for the finite family of blocks $J\cap\Z$
corresponding to the intervals $J$ in Corollary~\ref{cor:periodic}.
Thus, $V$ is an even trigonometric polynomial with $\min_\T V=1$
and $[V]_{A_1(\R)}\leq K$, and
$$
\|p\|_{2,V,\T}^2=1,\qquad
\sum_{B\in\mathcal B}\|S_Bp\|_{2,V,\T}^2\geq H.
$$
We note that $\|p\|_{2,\T}\leq1$, since $V\geq1$. Moreover,
applying the $A_1$ condition on $[0,1]$, we obtain
$\int_\T V\,dx\leq K$.

We choose the coefficients $a_n>0$ and the data
$V_n,p_n,\mathcal B_n$ recursively. We set $a_1:=1$.
Once $a_n$ and the data for $j<n$ have been chosen, we set
$$
M_{n-1}:=\left\|\sum_{j<n}a_jV_j\right\|_\infty,\qquad
H_n:=\frac{n^2}{a_n}(M_{n-1}+a_n+1),
$$
with $M_0=0$. We choose $V_n,p_n,\mathcal B_n$ as above with
$H=H_n$ and then set
$$
a_{n+1}:=\min\left\{\frac{a_n}{2},
                     \frac{1}{2K\|p_n\|_\infty^2}\right\}.
$$

We set
$$
a:=\sum_{j\geq1}a_j,\qquad
w:=\frac{1}{a}\sum_{j\geq1}a_jV_j.
$$
Since $a_{j+1}\leq a_j/2$, we have $1\leq a\leq2$.
By monotone convergence and the estimates $\int_\T V_j\,dx\leq K$,
we obtain $\int_\T w\,dx\leq K$. Thus, the defining series is finite almost everywhere.
On the null set where it diverges, we set $w=1$.
This gives an even, $1$-periodic weight with $w\geq1$.
For every bounded interval $I\subset\R$, the continuity of $V_j$
and the estimate $[V_j]_{A_1(\R)}\leq K$ give
$\avg{V_j}{I}\leq K V_j(x)$ for every $x\in I$.
Summing these inequalities with coefficients $a_j/a$, we obtain
$\avg{w}{I}\leq K w(x)$ for almost every $x\in I$.
Hence $[w]_{A_1(\R)}\leq K$.

We next estimate $\|p_n\|_{2,w,\T}^2$. Since
$\sum_{j>n}a_j\leq2a_{n+1}$, the choice of $a_{n+1}$ gives
$$
\sum_{j>n}a_j\int_\T |p_n|^2V_j\,dx
\leq 2a_{n+1}K\|p_n\|_\infty^2\leq1.
$$
The terms with $j<n$ contribute at most
$M_{n-1}\|p_n\|_{2,\T}^2\leq M_{n-1}$, while the term with $j=n$
equals $a_n$ by the normalization of $p_n$. Consequently,
$$
a\|p_n\|_{2,w,\T}^2\leq M_{n-1}+a_n+1.
$$
For the projections, we use the lower bound $aw\geq a_nV_n$.
Since the lower bound for $w$ holds almost everywhere,
the choice of $H_n$ gives
$$
\sum_{B\in\mathcal B_n}\|S_Bp_n\|_{2,w,\T}^2
\geq\frac{a_nH_n}{a}
\geq n^2\|p_n\|_{2,w,\T}^2.
$$

Since the union of the blocks in each $\mathcal B_n$ is bounded,
we may choose integers $m_n$ so that the sets
$m_n+\bigcup_{B\in\mathcal B_n}B$ are pairwise disjoint.
We set
$$
\mathcal J:=\bigcup_{n\geq1}\{m_n+B:B\in\mathcal B_n\},
\qquad q_n(x):=\e^{2\pi i m_nx}p_n(x).
$$
Thus, $\mathcal J$ is a countable family of pairwise disjoint
blocks in $\Z$. For every $B\in\mathcal B_n$, we have
$$
S_{m_n+B}q_n(x)=\e^{2\pi i m_nx}S_Bp_n(x).
$$
Since $|q_n|=|p_n|$, it follows that
$$
\sum_{B\in\mathcal B_n}\|S_{m_n+B}q_n\|_{2,w,\T}^2
\geq n^2\|q_n\|_{2,w,\T}^2.
$$

We enumerate $\mathcal J=\{B_1,B_2,\ldots\}$ and, for each
integer $N\geq1$, set
$$
T_Ng:=(S_{B_1}g,\ldots,S_{B_N}g,0,\ldots),
\qquad g\in L^2(\T,w\,dx).
$$
We note that $g\in L^2(\T)$, since $w\geq1$. For each block $B$,
the Cauchy--Schwarz inequality and Parseval's identity give
$\|S_Bg\|_\infty^2\leq(\#B)\|g\|_{2,\T}^2$.
Since $w$ is integrable on $\T$, each $T_N$ is a bounded linear
operator from $L^2(\T,w\,dx)$ into $L^2(\T,w\,dx;\ell^2)$.
For each $n$, we may choose $N$ so that
$\{m_n+B:B\in\mathcal B_n\}\subset\{B_1,\ldots,B_N\}$.
Applying the preceding lower bound to $T_Nq_n$, we obtain
$\|T_N\|\geq n$.

By the Banach--Steinhaus theorem, there exists a function
$f\in L^2(\T,w\,dx)$ such that
$$
\sup_N\|T_Nf\|_{L^2(\T,w\,dx;\ell^2)}=\infty.
$$
By monotone convergence, we have
$S^{\mathcal J}f\notin L^2(\T,w\,dx)$.
On the other hand, $f\in L^2(\T)$, and Parseval's identity and
the pairwise disjointness of the blocks give
$\|S^{\mathcal J}f\|_{2,\T}\leq\|f\|_{2,\T}$.
\end{proof}

We note that the weight in Corollary~\ref{cor:single-periodic-weight}
is necessarily essentially unbounded, by the estimate for bounded
weights at the beginning of this section. In particular, it has
no continuous representative.

\section{Passage to the real line and localization}

In this section, we transfer the periodic examples provided
by Corollary~\ref{cor:periodic} to the real line.
The transfer is performed in such a way that both the
weighted norm of the underlying function and the weighted
norm of the associated square function are preserved exactly. We then localize the resulting examples by replacing the
Schwartz functions obtained in the first step by compactly
supported smooth functions and restricting the integrals
defining the weighted norms of their square functions to
bounded intervals. These preparations will enable us to
combine the individual examples into a single counterexample
in the next section.

For a fixed $L\geq 2$, we choose trigonometric polynomials
$p$ and $W$ and a family $\mathcal B$ of compact intervals
in $\R$ satisfying the assertions of
Corollary~\ref{cor:periodic}.

We use the Schwartz function $\phi$ fixed in Section~2
and set $F_*:=\phi p$, where $p$ is viewed as a
$1$-periodic function on $\R$. We let
$$
\mathcal A:=
\{(a-1/4,b+1/4):[a,b]\in\mathcal B\}.
$$
Since any two distinct intervals in $\mathcal B$ are
separated by a distance of at least one, any two distinct
intervals in $\mathcal A$ are separated by a distance
of at least $1/2$. By the modulation property of the Fourier transform, we have
$$
\widehat{F_*}(\xi)
=\sum_{j\in\Z}\widehat p(j)\widehat\phi(\xi-j),
$$
where the sum is finite.
For each $j\in\Z$, the support of
$\widehat\phi(\cdot-j)$ is contained in
$(j-1/8,j+1/8)$.
Consequently, for $[a,b]\in\mathcal B$ and
$I=(a-1/4,b+1/4)$, this support is contained in $I$
if $j\in[a,b]\cap\Z$ and is disjoint from $I$ otherwise.
Here, we use the fact that the endpoints of all intervals
in $\mathcal B$ are integers.
It follows that
\begin{equation}\label{eq:transfer-projection}
S_I F_*=\phi\,S_{[a,b]\cap\Z}\,p.
\end{equation}

We next show that multiplication by $\phi$ preserves
the weighted norms under consideration.
We note that $\widehat{|\phi|^2}
=\widehat\phi*\overline{\widehat\phi(-\,\cdot)}$, 
and hence
$\supp\widehat{|\phi|^2}\subset[-1/4,1/4]$.
Moreover,
$\widehat{|\phi|^2}(0)=\|\phi\|_{L^2(\R)}^2=1$.
Thus, for every trigonometric polynomial
$v(x)=\sum_{j\in\Z}c_j\e^{2\pi i jx}$, we have
\begin{equation}\label{eq:transfer-mean}
\begin{aligned}
\int_\R|\phi(x)|^2v(x)\,dx
 =\sum_{j\in\Z}c_j\widehat{|\phi|^2}(-j) 
=c_0=\int_\T v(x)\,dx.
\end{aligned}
\end{equation}
Applying \eqref{eq:transfer-mean} with $v=W|p|^2$,
we obtain
$$
\|F_*\|_{L^2(W)}^2=\|p\|_{2,W,\T}^2.
$$
Similarly, for each $[a,b]\in\mathcal B$ and the
corresponding interval $I = (a-1/4,b+1/4) \in\mathcal A$,
\eqref{eq:transfer-projection} and
\eqref{eq:transfer-mean} yield
$$
\|S_I F_*\|_{L^2(W)}^2
=\|S_{[a,b]\cap\Z}\,p\|_{2,W,\T}^2.
$$
Summing these identities over all intervals in
$\mathcal A$, we obtain
$$
\|S^{\mathcal A}F_*\|_{L^2(W)}^2
=\sum_{J\in\mathcal B}
\|S_{J\cap\Z}\,p\|_{2,W,\T}^2.
$$
Consequently, by Corollary~\ref{cor:periodic},
\begin{equation}\label{eq:real-line-stage}
\|S^{\mathcal A}F_*\|_{L^2(W)}^2
\geq\frac L2(1-\e^{-1})\|F_*\|_{L^2(W)}^2.
\end{equation}
Thus, the quotient of the weighted norms is preserved
exactly in the passage to the real line.
Moreover, the $A_1$ characteristic of $W$ remains
bounded independently of $L$.

We now use the above construction to obtain a sequence
of examples on $\R$ for which the ratios of the
corresponding weighted norms tend to infinity.
For the purposes of the construction in the next section,
we also normalize the weights so that their minima are
equal to one.

For each integer $k\geq 1$, we carry out the above
construction with $L=64k^2$ and denote the resulting
weight, family of intervals, and Schwartz function by
$W^{(k)}$, $\mathcal A_k$, and $F_*^{(k)}$, respectively.
We set
$$
V_k:=\frac{W^{(k)}}{\min_{x\in[0,1]}W^{(k)}(x)}.
$$
Since $W^{(k)}$ is continuous, $1$-periodic, and bounded
below by one, the minimum in the denominator is attained
and is positive.
Thus, $V_k$ is a bounded continuous $1$-periodic weight
with $\min_\R V_k=1$.

By the invariance of the $A_1$ characteristic under
multiplication by positive constants, we have
$$
[V_k]_{A_1(\R)}=[W^{(k)}]_{A_1(\R)}\leq 3\e.
$$
Moreover, such a multiplication does not affect the
ratio of the squared weighted norms in
\eqref{eq:real-line-stage}.
Therefore, setting
$$
H_k:=\frac{F_*^{(k)}}{\|F_*^{(k)}\|_{L^2(V_k)}},
$$
we obtain a Schwartz function satisfying
$$
\|H_k\|_{L^2(V_k)}=1,\qquad
\|S^{\mathcal A_k}H_k\|_{L^2(V_k)}^2
\geq32k^2(1-\e^{-1})>16k^2.
$$
In particular,
$\|S^{\mathcal A_k}H_k\|_{L^2(V_k)}>4k$.

We proceed to the localization of the examples constructed
above. More precisely, we replace each $H_k$ by a compactly
supported smooth function $g_k$ and show that a sufficiently
large part of the integral defining the squared weighted
norm of $S^{\mathcal A_k}g_k$ is retained when the integration
is restricted to a bounded interval.

Using the cutoff $\chi$ fixed in Section~2 and the
dominated convergence theorem, we have
$\chi(\cdot/b)H_k\to H_k$ in $L^2(\R)$ as $b\to\infty$.
Since $V_k$ is bounded, we may choose an integer
$b_k\geq 1$ such that the function
$g_k:=\chi(\cdot/b_k)H_k$ satisfies
\begin{equation}\label{eq:localization-error}
\sqrt{\|V_k\|_\infty}\,
\|H_k-g_k\|_{L^2(\R)}<1/4.
\end{equation}
In particular, $g_k\in C_c^\infty(\R)$ and
$\|H_k-g_k\|_{L^2(V_k)}<1/4$.
Since $|g_k|\leq|H_k|$ and $\|H_k\|_{L^2(V_k)}=1$,
we have
$$
3/4<\|g_k\|_{L^2(V_k)}\leq 1.
$$

By Plancherel's theorem and the pairwise disjointness
of the intervals in $\mathcal A_k$, we obtain
$$
\begin{aligned}
\|S^{\mathcal A_k}(H_k-g_k)\|_{L^2(V_k)}^2
&\leq\|V_k\|_\infty
\sum_{I\in\mathcal A_k}
\|S_I(H_k-g_k)\|_{L^2(\R)}^2\\
&\leq\|V_k\|_\infty
\|H_k-g_k\|_{L^2(\R)}^2<1/16.
\end{aligned}
$$
Consequently, by the triangle inequality in
$L^2(V_k;\ell^2(\mathcal A_k))$,
$$
\begin{aligned}
\|S^{\mathcal A_k}g_k\|_{L^2(V_k)}
&\geq\|S^{\mathcal A_k}H_k\|_{L^2(V_k)}
-\|S^{\mathcal A_k}(H_k-g_k)\|_{L^2(V_k)}\\
&>4k-1/4>3k.
\end{aligned}
$$

Finally, by the monotone convergence theorem,
$$
\lim_{c\to\infty}
\sum_{I\in\mathcal A_k}\int_{-c}^c
|S_Ig_k(x)|^2V_k(x)\,dx
=\|S^{\mathcal A_k}g_k\|_{L^2(V_k)}^2>9k^2.
$$
Hence, we may choose an integer $c_k\geq 1$ such that
\begin{equation}\label{eq:window}
\sum_{I\in\mathcal A_k}\int_{-c_k}^{c_k}
|S_Ig_k(x)|^2V_k(x)\,dx>4k^2.
\end{equation}

We summarize the results of this section in the following
proposition, which provides the starting point for the
construction in the next section.

\begin{prop}\label{prop:localized}
For each integer $k\geq 1$, there exist a bounded
continuous $1$-periodic weight $V_k$, a finite family
$\mathcal A_k$ of pairwise disjoint bounded open intervals
in $\R$, a function $g_k\in C_c^\infty(\R)$, and an
integer $c_k\geq 1$ satisfying the following conditions:
\begin{enumerate}
\item[(i)] $\min_\R V_k=1$ and $[V_k]_{A_1(\R)}\leq 3\e$;
\item[(ii)] $3/4<\|g_k\|_{L^2(V_k)}\leq 1$;
\item[(iii)]
$$
\sum_{I\in\mathcal A_k}\int_{-c_k}^{c_k}
|S_Ig_k(x)|^2V_k(x)\,dx>4k^2.
$$
\end{enumerate}
\end{prop}

\section{Construction of the counterexample}

In this section, we complete the proof of
Theorem~\ref{th:main} by combining the individual examples
provided by Proposition~\ref{prop:localized} into a single
counterexample. More precisely, we construct an even, continuous
$A_1$ weight $w\geq 1$ on $\R$ and a countable family
$\cI$ of pairwise disjoint bounded intervals such that
the associated Rubio de Francia square function
$S^{\cI}$ is unbounded on $L^2(w)$.

The construction relies on two independent operations.
In the spatial variable, we combine suitably translated
restrictions of the periodic weights $V_k$ into a single
weight $w$, preserving continuity and the common bound
on their $A_1$ characteristics. In the frequency variable,
we translate the finite families $\mathcal A_k$ so that
their union consists of pairwise disjoint intervals.
By translating and modulating the corresponding test
functions, we retain the localized lower bounds obtained
in the preceding section.

\begin{proof}[Proof of Theorem~\ref{th:main}]
For each integer $k\geq 1$, let $V_k$, $\mathcal A_k$,
$g_k$, and $c_k$ be as in Proposition~\ref{prop:localized}.
%\textit{Step 1. Construction of the weight.}
We first construct a single weight $w$ from the sequence
of periodic weights $(V_k)_{k\geq 1}$.
The fact that each $V_k$ attains its minimum value one
allows us to restrict these weights to suitably chosen
bounded intervals and combine their translates into
a continuous weight without increasing the common
bound on their $A_1$ characteristics.

For each $k\geq 1$, we choose $y_k\in[0,1)$ such that
$V_k(y_k)=1$.
Since $\supp g_k$ and $[-c_k,c_k]$ are bounded, we may
choose an integer $m_k\geq 1$ such that both sets are
contained in the interior of the interval
$$
[a_k,d_k]:=[y_k-m_k,y_k+m_k].
$$
By the periodicity of $V_k$, we have
$V_k(a_k)=V_k(d_k)=1$.

To place these intervals on the positive half-line,
we set $\ell_k:=d_k-a_k$ and define
$$
s_1:=0,\qquad s_{k+1}:=s_k+\ell_k+1,\qquad
J_k:=[s_k,s_k+\ell_k].
$$
Setting $t_k:=s_k-a_k$, we have
$J_k=t_k+[a_k,d_k]$.
Moreover, consecutive intervals $J_k$ and $J_{k+1}$
are separated by a distance of one.

We define $w$ on $[0,\infty)$ by
\begin{equation}\label{eq:globalweight}
w(x):=
\begin{cases}
V_k(x-t_k),& x\in J_k\text{ for some }k\geq1,\\
1,& \text{otherwise}.
\end{cases}
\end{equation}

We extend $w$ to an even function on $\R$ by setting
$w(x):=w(-x)$ for $x<0$.
Since $s_{k+1}\geq s_k+1$, every bounded interval in
$[0,\infty)$ meets only finitely many of the intervals
$J_k$. Furthermore, the translated weight $V_k(\cdot-t_k)$
takes the value one at both endpoints of $J_k$.
Consequently, $w$ is continuous on $[0,\infty)$, and hence
on $\R$. By construction, $w\geq1$ and $w(0)=1$.

We next estimate the $A_1$ characteristic of $w$.
By Proposition~\ref{prop:localized}(i), we have
$[V_k]_{A_1(\R)}\leq3\e$ for every $k\geq1$. We first consider a bounded interval $J\subset[0,\infty)$
of positive length. If $J\subset J_k$ for some $k\geq1$, then, by the
definition of $w$ and the invariance of the $A_1$
characteristic under translations, we have
$$
\frac{1}{|J|}\int_J w(x)\,dx
\leq3\e\inf_J w.
$$
Otherwise, for every $k$ such that $J\cap J_k$ has
positive length, the closure of $J\cap J_k$ contains
at least one endpoint of $J_k$.
Since $w$ is continuous and takes the value one at
both endpoints of $J_k$, we have
$\inf_{J\cap J_k}w=1$.
Applying the $A_1$ condition on $V_k$ to the interval
$(J\cap J_k)-t_k$, we obtain
$$
\int_{J\cap J_k}w(x)\,dx
\leq3\e|J\cap J_k|.
$$
Setting $G:=J\setminus\bigcup_{k\geq1}J_k$ and noting
that $w=1$ on $G$, we obtain
$$
\begin{aligned}
\int_J w(x)\,dx
&=\sum_{k\geq1}\int_{J\cap J_k}w(x)\,dx+|G|\\
&\leq3\e\sum_{k\geq1}|J\cap J_k|+|G|\\
&\leq3\e|J|
\leq3\e|J|\inf_J w.
\end{aligned}
$$
Thus, the $A_1$ inequality holds with constant $3\e$
for every bounded interval contained in $[0,\infty)$.
By the evenness of $w$, the same inequality holds for
every bounded interval contained in $(-\infty,0]$.

It remains to consider intervals containing zero in
their interior.
Let $J$ be such an interval and write
$\overline J=[-a,b]$, where $a,b>0$.
Since $w\geq1$ and $w(0)=1$, we have
$\inf_J w=1$.
Using the evenness of $w$ and applying the estimates
established above to the intervals $[0,a]$ and $[0,b]$,
we obtain
$$
\begin{aligned}
\int_J w(x)\,dx
&=\int_0^a w(x)\,dx+\int_0^b w(x)\,dx\\
&\leq3\e(a+b)
=3\e|J|\inf_J w.
\end{aligned}
$$
Consequently, $w$ is an even, continuous weight on $\R$
satisfying $w\geq1$ and
\begin{equation}\label{eq:global-A1}
[w]_{A_1(\R)}\leq3\e.
\end{equation}

\smallskip
\noindent
%\textit{Step 2. Construction of the family of intervals.}
We next combine the finite families $\mathcal A_k$
into a single countable family $\cI$ of pairwise
disjoint bounded intervals.
Although the intervals within each $\mathcal A_k$
are pairwise disjoint, intervals belonging to different
families may intersect.
We therefore translate the families in the frequency
variable so that they occupy mutually disjoint
frequency ranges.

For each $k\geq 1$, we denote by $\alpha_k$ and $\beta_k$
the left and right endpoints, respectively, of the
convex hull of $\bigcup_{I\in\mathcal A_k}I$.
Since $\mathcal A_k$ is a nonempty finite family of
bounded intervals, both endpoints are finite.

We define a sequence $(\xi_k)_{k\geq 1}$ by
$$
\xi_1:=-\alpha_1,\qquad
\xi_{k+1}:=\xi_k+\beta_k+1-\alpha_{k+1},
$$
and set
\begin{equation}\label{eq:globalbands}
\cI_k:=\{I+\xi_k:I\in\mathcal A_k\},\qquad
\cI:=\bigcup_{k\geq 1}\cI_k.
\end{equation}
The convex hull of $\bigcup_{I\in\cI_k}I$ has endpoints
$\alpha_k+\xi_k$ and $\beta_k+\xi_k$.
By the choice of $\xi_{k+1}$, we have
$$
\alpha_{k+1}+\xi_{k+1}=\beta_k+\xi_k+1.
$$
Thus, the convex hulls corresponding to consecutive
families are separated by a distance of one.
In particular, intervals belonging to different
families $\cI_k$ are disjoint.
Since the intervals within each $\cI_k$ are also
pairwise disjoint, $\cI$ is a countable family of
pairwise disjoint bounded open intervals in~$\R$.

\smallskip
\noindent
%\textit{Step 3. Unboundedness of the square function.}
Having constructed the weight $w$ and the family $\cI$,
we now show that the associated square function
$S^{\cI}$ is unbounded on $L^2(w)$.
To this end, we construct a sequence of functions
$f_k\in C_c^\infty(\R)$ satisfying
$$
\|f_k\|_{L^2(w)}=1,\qquad
\|S^{\cI}f_k\|_{L^2(w)}>2k.
$$
The functions $f_k$ are obtained from the functions
$g_k$ by translation, modulation, and normalization.

For each $k\geq 1$, we set
$$
f_k(x):=
\frac{\e^{2\pi i\xi_k x}g_k(x-t_k)}
{\|g_k\|_{L^2(V_k)}}.
$$
Since $\supp g_k\subset(a_k,d_k)$, we have
$\supp f_k\subset J_k$.
In particular, $f_k\in C_c^\infty(\R)$.
By the definition of $w$ in \eqref{eq:globalweight},
we obtain
$$
\begin{aligned}
\|f_k\|_{L^2(w)}^2
&=\frac{1}{\|g_k\|_{L^2(V_k)}^2}
\int_{J_k}|g_k(x-t_k)|^2V_k(x-t_k)\,dx\\
&=\frac{1}{\|g_k\|_{L^2(V_k)}^2}
\int_\R|g_k(y)|^2V_k(y)\,dy
=1.
\end{aligned}
$$

By the translation and modulation properties of
the Fourier transform, we have
$$
\widehat f_k(\eta)=
\frac{\e^{-2\pi i t_k(\eta-\xi_k)}
\widehat g_k(\eta-\xi_k)}
{\|g_k\|_{L^2(V_k)}}.
$$
For each $I\in\mathcal A_k$, using the identity
$\mathbf{1}_{I+\xi_k}(\eta)
=\mathbf{1}_I(\eta-\xi_k)$, we obtain
\begin{equation}\label{eq:globalprojection}
S_{I+\xi_k}f_k(x)=
\frac{\e^{2\pi i\xi_k x}(S_Ig_k)(x-t_k)}
{\|g_k\|_{L^2(V_k)}}.
\end{equation}

We set $Q_k:=t_k+[-c_k,c_k]$.
By the choice of $[a_k,d_k]$, we have $Q_k\subset J_k$,
and hence $w(x)=V_k(x-t_k)$ for $x\in Q_k$.
It follows from \eqref{eq:globalprojection} that
$$
\begin{aligned}
\sum_{J\in\cI_k}\int_{Q_k}|S_Jf_k(x)|^2w(x)\,dx
&=\frac{1}{\|g_k\|_{L^2(V_k)}^2}
\sum_{I\in\mathcal A_k}
\int_{-c_k}^{c_k}|S_Ig_k(y)|^2V_k(y)\,dy\\
&>4k^2,
\end{aligned}
$$
where the last inequality follows from
Proposition~\ref{prop:localized}(ii)--(iii).
Since $\cI_k\subset\cI$, we obtain
\begin{equation}\label{eq:global-lower-bound}
\|S^{\cI}f_k\|_{L^2(w)}^2
\geq\sum_{J\in\cI_k}\int_{Q_k}|S_Jf_k(x)|^2w(x)\,dx
>4k^2.
\end{equation}
Consequently,
$$
\sup_{k\geq 1}\|S^{\cI}f_k\|_{L^2(w)}=\infty,
$$
which proves that $S^{\cI}$ is unbounded on $L^2(w)$.

\medskip
\noindent
%\textit{Step 4. Existence of a single function.}
It remains to show that there exists a function
$f\in L^2(w)$ such that $S^{\cI}f\notin L^2(w)$.
To this end, we apply the Banach--Steinhaus theorem
to a sequence of bounded linear operators obtained
by truncating the family $\cI$ and restricting the
resulting Fourier projections to bounded intervals
in the spatial variable.

We enumerate $\cI=\{I_1,I_2,\ldots\}$ and, for each
integer $N\geq 1$, define a linear operator
$T_N:L^2(w)\to L^2(w;\ell^2)$ by
$$
T_Nf:=\mathbf{1}_{[-N,N]}
(S_{I_1}f,\ldots,S_{I_N}f,0,\ldots).
$$
Since $w\geq 1$, we have $L^2(w)\subset L^2(\R)$,
and hence the Fourier projections $S_{I_j}f$ are
well defined for every $f\in L^2(w)$.
Moreover, since $w$ is continuous,
$M_N:=\max_{[-N,N]}w$ is finite.
By Plancherel's theorem and the pairwise disjointness
of the intervals in $\cI$, we obtain
$$
\begin{aligned}
\|T_Nf\|_{L^2(w;\ell^2)}^2
&=\int_{-N}^N\sum_{j=1}^N|S_{I_j}f(x)|^2w(x)\,dx\\
&\leq M_N\sum_{j=1}^N\|S_{I_j}f\|_{L^2(\R)}^2\\
&=M_N\sum_{j=1}^N\int_{I_j}|\widehat f(\xi)|^2\,d\xi\\
&\leq M_N\|f\|_{L^2(\R)}^2
\leq M_N\|f\|_{L^2(w)}^2.
\end{aligned}
$$
Thus, each $T_N$ is a bounded linear operator from
$L^2(w)$ into $L^2(w;\ell^2)$.

We now show that the sequence $(T_N)_{N\geq 1}$ is not
uniformly bounded.
For each $k\geq 1$, since $\cI_k$ is finite and $Q_k$
is bounded, we may choose an integer $N_k\geq 1$
such that
$$
\cI_k\subset\{I_1,\ldots,I_{N_k}\},\qquad
Q_k\subset[-N_k,N_k].
$$
By \eqref{eq:global-lower-bound}, we then have
$$
\|T_{N_k}f_k\|_{L^2(w;\ell^2)}^2
\geq\sum_{J\in\cI_k}
\int_{Q_k}|S_Jf_k(x)|^2w(x)\,dx
>4k^2.
$$
Since $\|f_k\|_{L^2(w)}=1$, it follows that
$$
\sup_{N\geq 1}
\|T_N\|_{\mathcal L(L^2(w),L^2(w;\ell^2))}=\infty.
$$
Consequently, by the Banach--Steinhaus theorem,
there exists a function $f\in L^2(w)$ such that
$$
\sup_{N\geq 1}\|T_Nf\|_{L^2(w;\ell^2)}=\infty.
$$

By the monotone convergence theorem, we obtain
$$
\begin{aligned}
\|S^{\cI}f\|_{L^2(w)}^2
&=\int_\R\sum_{j\geq 1}|S_{I_j}f(x)|^2w(x)\,dx\\
&=\lim_{N\to\infty}
\int_{-N}^N\sum_{j=1}^N|S_{I_j}f(x)|^2w(x)\,dx\\
&=\lim_{N\to\infty}\|T_Nf\|_{L^2(w;\ell^2)}^2
=\infty.
\end{aligned}
$$
On the other hand, since $f\in L^2(\R)$, Plancherel's
theorem and the pairwise disjointness of the intervals
in $\cI$ give
$$
\|S^{\cI}f\|_{L^2(\R)}^2
=\sum_{I\in\cI}\int_I|\widehat f(\xi)|^2\,d\xi
\leq\|f\|_{L^2(\R)}^2<\infty.
$$
Thus,
$$
f\in L^2(w)\subset L^2(\R),\qquad
S^{\cI}f\in L^2(\R)\setminus L^2(w).
$$
This completes the proof of Theorem~\ref{th:main}.
\end{proof}

\medskip

\section*{Research background and the role of OpenAI models}

The results presented in this paper emerged from a broader
research project conducted by the author with the assistance
of OpenAI models.
The author's initial expectation was that Rubio de
Francia's question would have an affirmative answer.
Several lines of investigation led to equivalent reformulations
of the problem and to positive results under additional
assumptions on the weight, the family of intervals, or
their interaction. These results are of independent
interest and will be presented elsewhere.

Alongside these investigations, several attempts were made
to construct a counterexample. For instance, we considered
approaches based on translated copies of test functions
and on weights of the form $(M\mathbf{1}_E)^\delta$,
which belong to $A_1$ for $\delta\in(0,1)$ and measurable
sets $E$ of positive measure, by a result of Coifman
and Rochberg \cite[Proposition~2]{cr}.

The successful approach emerged from the subsequent
investigation of products of dilates, the organization
of their frequencies, and the control of the $A_1$
characteristics of the resulting weights.
Two ingredients of the final construction, initially
investigated in different contexts, were a recursive
grouping of frequencies and an exact factorization
of Fourier projections of products of dilates.
Their combination led to the exact recurrence relations
established in this paper and to a complete counterexample
on $\R$, documented in a working manuscript dated
November 27, 2026.

The author became aware of the related preprint
\cite{ss} on November 30, 2026, after completing
the present manuscript, and subsequently included
a comparison of the two approaches in the Introduction.

The OpenAI models GPT-6.1 Sol and GPT-6.2 Astra
were used throughout the project to explore possible
approaches, test intermediate statements, identify
limitations of earlier arguments, and refine the
mathematical construction.
Their role was therefore not limited to editorial assistance.

The author directed the research, critically evaluated
the proposed arguments, verified the final proofs, and
takes full responsibility for the mathematical results
and the content of the paper.

\end{document}